\documentclass[11pt]{article}
\usepackage[margin=1.15in]{geometry}
\usepackage{amsmath,amssymb,amsthm,mathtools}
\usepackage[T1]{fontenc}
\usepackage{lmodern}
\usepackage{microtype}
\usepackage[colorlinks=true,linkcolor=black,citecolor=black,urlcolor=black]{hyperref}

\newtheorem{theorem}{Theorem}[section]
\newtheorem{lemma}[theorem]{Lemma}
\newtheorem{proposition}[theorem]{Proposition}
\theoremstyle{definition}
\newtheorem{definition}[theorem]{Definition}
\theoremstyle{remark}
\newtheorem{remark}[theorem]{Remark}
\numberwithin{equation}{section}

\newcommand{\R}{\mathbb{R}}
\newcommand{\C}{\mathbb{C}}
\newcommand{\E}{\mathbb{E}}
\renewcommand{\P}{\mathbb{P}}
\newcommand{\dbar}{\overline{\partial}}
\newcommand{\W}{W^{s,2}\big(A^{0,1}(X,T^{1,0}X)\big)}
\newcommand{\norm}[1]{\lVert #1\rVert}
\DeclareMathOperator{\dist}{dist}
\DeclareMathOperator{\rank}{rank}

\title{Brownian motion on regular Kuranishi loci and stochastic deformations of complex structures}
\author{Andrej Srakar\\[2pt]
{\small Jo\v{z}ef Stefan Institute, Ljubljana, and University of Ljubljana, Slovenia}\\[2pt]
{\small\href{mailto:andrej.srakar@ijs.si}{\texttt{andrej.srakar@ijs.si}}}}
\date{}

\begin{document}
\maketitle

\begin{abstract}
We construct a geometrically specified diffusion on the regular part of a Sobolev Kuranishi space of a compact complex manifold. The Kuranishi map embeds the regular deformation locus into a Sobolev space of Beltrami differentials; pulling back the real $L^2$ inner product defines a Riemannian metric on this finite-dimensional locus. We prove that the metric is positive definite under the standard harmonic normalization of the Kuranishi map, and construct the associated Brownian motion, locally and up to exit from a relatively compact coordinate domain. The resulting diffusion has generator one half of the Laplace--Beltrami operator, is characterized by its martingale problem, and has the usual local transition-density and short-time heat-kernel properties. Its image under the Kuranishi map is an adapted, path-continuous random family of integrable Beltrami differentials. We derive the corresponding Hilbert-space-valued It\^o equation, in which the It\^o drift is one half of the mean-curvature vector of the Kuranishi immersion into the real $L^2$ Hilbert space. We also retain a general constraint-preservation theorem for tangent Stratonovich equations, and establish local stochastic-flow, stability, and exit-time results. All constructions are local in a fixed Kuranishi slice; no global moduli-space diffusion or global random coordinate map on the underlying manifold is asserted.
\end{abstract}


\section{Introduction}

Let $X$ be a compact complex manifold of complex dimension $n=\dim_{\C}X$ equipped with a reference complex structure $J_0$. After fixing the underlying smooth manifold, any sufficiently small almost-complex deformation of $J_0$ is represented by a Beltrami differential
\[
\varphi\in A^{0,1}(X,T^{1,0}X).
\]
In a local holomorphic coordinate system for $J_0$, the $(0,1)$-tangent subbundle $T^{0,1}_{J_\varphi}X$ of the deformed almost-complex structure $J_\varphi$ is given as the graph of $-\varphi$ over $T^{0,1}X$. By the Newlander--Nirenberg theorem \cite{NN} (in its H\"older-regular form \cite{NW} when $\varphi$ is not smooth), $J_\varphi$ is integrable if and only if $\varphi$ satisfies the Maurer--Cartan equation
\begin{equation}\label{eq:MC}
\dbar\varphi+\tfrac12[\varphi,\varphi]=0,
\end{equation}
where $[\cdot,\cdot]$ denotes the graded Lie bracket on $A^{0,\bullet}(X,T^{1,0}X)$ induced by the Fr\"olicher--Nijenhuis bracket. The local analytic geometry of the solution set of \eqref{eq:MC} is governed by Kuranishi theory \cite{Kod,Kur}; see also \cite{KS}.

The objective of this paper is to put a geometrically specified local diffusion on a smooth finite-dimensional part of the Kuranishi deformation space and to study its lift to Beltrami differentials. The distinguished choice considered here is Brownian motion for a Riemannian metric induced by the Kuranishi map itself: the map into the Sobolev space of Beltrami differentials pulls back the real $L^2$ inner product to the regular deformation locus. This choice makes the stochastic dynamics depend on the deformation geometry rather than on an arbitrary list of tangent vector fields. We also prove a general constraint-preservation theorem for tangent Stratonovich systems, which supplies a useful local framework beyond the Brownian example. The probabilistic content is the construction and analysis of a specific diffusion whose generator is fixed by the deformation geometry, together with the stochastic evolution equation satisfied by its image in the Sobolev space of Beltrami differentials. We use standard Brownian-motion and heat-kernel theory as tools, and do not present those general results as new. The contribution is the Kuranishi-induced metric and the resulting constrained stochastic deformation process.

This distinction between parameter-space dynamics and global diffeomorphisms is essential: a compact complex manifold admits no global coordinate map to $\C^n$, and local holomorphic charts are unique only up to local biholomorphisms. Consequently, a stochastic evolution of complex structures should not be modeled as a global random coordinate diffeomorphism of $X$. Instead, our state variable is the finite-dimensional Kuranishi parameter, or equivalently its image Beltrami differential in a fixed gauge slice. Local holomorphic coordinates are then determined at each state by deterministic deformation theory.

\subsection{The local stochastic model}

Fix an integer Sobolev index $s>2n+3$. This threshold ensures that all pointwise products and first-order bilinear differential operators are continuous on the Sobolev spaces below, and yields $C^{2,\alpha}$ classical representatives via Sobolev embedding. Near the origin in the finite-dimensional harmonic space
\[
H^1(X,T^{1,0}X)\simeq\mathcal H^{0,1}(X,T^{1,0}X),
\]
Kuranishi's construction supplies an analytic map $\Phi$ into $\W$ taking values in a fixed gauge slice, together with a finite-dimensional analytic obstruction map $\kappa$. The zero locus of $\kappa$ parametrizes small integrable deformations modulo the chosen gauge equivalence.

Because the full zero locus of $\kappa$ may be singular, we restrict our dynamics to an open region where it forms a smooth embedded submanifold $S$. Specifically, let $V\subset\R^N$ be open, let $\kappa:V\to\R^q$ be $C^3$, and assume that $S=\kappa^{-1}(0)\cap V$ is a relatively closed $C^2$ embedded submanifold of $V$ such that $D\kappa$ has constant rank on an open neighborhood of $S$ in $V$. Let
\[
\Phi:V\longrightarrow \W
\]
be a $C^3$ map such that $\Phi(a)$ solves \eqref{eq:MC} whenever $a\in S$. The stochastic dynamics on $S$ are driven by Stratonovich vector fields tangent to $S$.

\subsection{Main result and scope}

Our principal result constructs the Brownian diffusion associated with the induced metric, identifies its generator and martingale problem, and proves that its Kuranishi lift is a stochastic family of integrable complex structures. The general tangent-Stratonovich result is retained as a supporting theorem.

\begin{theorem}[General tangent-diffusion theorem]\label{thm:tangential}
Let $X$, $s$, $V$, $\kappa$, $S$, and $\Phi$ be as in Section~\ref{sec:model-def} (Definition~\ref{def:chart}). Let $U\Subset V$ be a relatively compact open set, and let $K\subset U$ be compact. Let $b,\sigma_1,\dots,\sigma_m$ be $C^2$ vector fields on an open neighborhood of $\overline U$ with bounded derivatives through order two there, and assume the tangency condition
\begin{equation}\label{eq:tangency}
b(a),\ \sigma_j(a)\in T_aS\qquad\text{for all }a\in S\cap\overline U,\ 1\le j\le m.
\end{equation}
Then, for every filtered probability space $(\Omega,\mathcal F,(\mathcal F_t)_{t\ge0},\P)$ satisfying the usual conditions and carrying an $m$-dimensional $(\mathcal F_t)$-Brownian motion $B=(B^1,\dots,B^m)$, and for every $(S\cap K)$-valued, $\mathcal F_0$-measurable random variable $A_0$, the Stratonovich equation
\begin{equation}\label{eq:SDE}
dA_t=b(A_t)\,dt+\sum_{j=1}^m\sigma_j(A_t)\circ dB^j_t
\end{equation}
admits a pathwise unique, continuous, $(\mathcal F_t)$-adapted solution up to the first exit time
\[
\tau_U=\inf\{t\ge0:A_t\notin U\}.
\]
Almost surely, $A_t\in S$ for every $0\le t<\tau_U$ (and also for $t=\tau_U$ if $\tau_U<\infty$). Consequently, the lifted process
\[
\mu_t:=\Phi(A_t),\qquad 0\le t<\tau_U,
\]
is an adapted, path-continuous $\W$-valued process satisfying the Maurer--Cartan equation \eqref{eq:MC} at every time $t<\tau_U$. Moreover, for every $T<\infty$, the stopped process $(\mu_{t\wedge\tau_U})_{t\in[0,T]}$ is a Borel random variable in $C([0,T],\W)$, and the solution depends continuously in probability, uniformly on compact time intervals prior to exit, on the initial datum $A_0$ in the following sense: if $K\subset\operatorname{int}K'$ for a compact $K'\subset U$, and $A_0^n,A_0$ are $(S\cap K)$-valued $\mathcal F_0$-measurable with $A_0^n\to A_0$ in probability, then for every $T<\infty$
\[
\sup_{t\le T\wedge\tau^n_{K'}\wedge\tau_{K'}}\norm{\mu^n_t-\mu_t}_{W^{s,2}}\longrightarrow0\quad\text{in probability},
\]
where $\tau_{K'}$, $\tau^n_{K'}$ are the exit times of $A$, $A^n$ from $K'$.
\end{theorem}

\begin{remark}\label{rem:scope}
Theorem~\ref{thm:tangential} is strictly local both in parameter space and in the deformation-theoretic sense. The process is stopped upon exiting the relatively compact chart $U$, and we make no assertion regarding global existence, compactness of the moduli space, existence of a smooth transition density, global diffeomorphisms of $X$, or preservation of a volume form.
\end{remark}

\section{Analytic deformation setup}\label{sec:setup}

\subsection{Sobolev spaces and the Fr\"olicher--Nijenhuis bracket}\label{sec:model-def}

Fix a smooth Hermitian metric on $X$ and let $W^{\ell,2}(A^{0,q}(X,T^{1,0}X))$ denote the $L^2$-Sobolev completion of smooth $T^{1,0}X$-valued $(0,q)$-forms \cite[Chapter~13]{Tay}. Since the real dimension of $X$ is $2n$, the Sobolev multiplication theorem on compact manifolds \cite[Chapter~13]{Tay} implies that for $s>n+1$, pointwise multiplication is continuous on $W^{s,2}$ and first-order bilinear differential operators map continuously as
\[
W^{s,2}\times W^{s,2}\longrightarrow W^{s-1,2}.
\]
Because the bracket $[\cdot,\cdot]$ in \eqref{eq:MC} is a first-order bilinear differential operator, it is bounded from $W^{s,2}\times W^{s,2}$ to $W^{s-1,2}$ throughout this range. Our stronger hypothesis $s>2n+3$ guarantees classical representatives with at least two H\"older-continuous derivatives and avoids borderline Sobolev embedding cases when passing to local charts.

The triple $(A^{0,\bullet}(X,T^{1,0}X),\dbar,[\cdot,\cdot])$ forms a differential graded Lie algebra whose Maurer--Cartan elements describe small integrable deformations of $J_0$. The Sobolev spaces serve purely as a Banach analytic setting in which all differential identities initially defined on smooth forms extend by continuity.

\begin{remark}[Sign conventions]\label{rem:sign}
The sign in the graph representation of $T^{0,1}_{J_\varphi}X$ varies across references \cite{Kob,Kod}. We fix the convention under which integrability is equivalent to \eqref{eq:MC}; changing the graph sign reverses the sign of the quadratic term without affecting any analytical or probabilistic result below.
\end{remark}

\subsection{Hodge decomposition and the Kuranishi map}

Let $\dbar^*$ denote the formal $L^2$-adjoint of $\dbar$ with respect to the fixed Hermitian metric, $G$ the Green operator for the $\dbar$-Laplacian $\Delta_{\dbar}=\dbar\dbar^*+\dbar^*\dbar$ on the orthogonal complement of the harmonic space $\mathcal H^{0,q}(X,T^{1,0}X)$, and $H$ the orthogonal projection onto harmonic forms. The Hodge homotopy operator $h=\dbar^*G$ satisfies
\[
\dbar h+h\dbar=I-H
\]
on $W^{\ell,2}(A^{0,q}(X,T^{1,0}X))$. Note that $X$ is closed, so this is compact-manifold Hodge theory rather than the $\dbar$-Neumann problem on domains with boundary.

In the Kuranishi gauge $\dbar^*\varphi=0$, one solves the fixed-point equation
\begin{equation}\label{eq:fixedpoint}
\varphi(a)=a-\tfrac12h[\varphi(a),\varphi(a)]
\end{equation}
for small harmonic parameters $a\in\mathcal H^{0,1}(X,T^{1,0}X)$. By the analytic implicit function theorem in Banach spaces, \eqref{eq:fixedpoint} admits a unique small solution $\varphi(a)\in\W$ for $a$ in a neighborhood of $0$ (here $h:W^{s-1,2}\to W^{s,2}$ gains one derivative, which compensates the loss in the bracket). The obstruction map is
\[
\kappa(a):=H[\varphi(a),\varphi(a)]\in\mathcal H^{0,2}(X,T^{1,0}X).
\]
The assertion that its zero set is precisely the integrable locus is not a consequence of harmonic projection alone. It is the Kuranishi reduction lemma: the fixed-point equation, the gauge condition $\dbar^*\varphi(a)=0$, the Hodge identity $\dbar h+h\dbar=I-H$, and the graded Jacobi (Bianchi) identity imply that the full Maurer--Cartan defect vanishes if and only if its harmonic obstruction vanishes. We use this standard conclusion of Kuranishi theory, with the sign convention fixed in \eqref{eq:MC}; see \cite{Kod,Kur}. In particular, throughout this paper the implication
\[
\kappa(a)=0\quad\Longrightarrow\quad
\dbar\Phi(a)+\tfrac12[\Phi(a),\Phi(a)]=0
\]
is part of the Kuranishi chart hypothesis, not an inference from applying $H$ to the Maurer--Cartan equation alone.

Rather than reproving Kuranishi's reduction, we isolate the exact properties required for our stochastic analysis.

\begin{definition}[Sobolev Kuranishi chart]\label{def:chart}
A \emph{Sobolev Kuranishi chart of order $s$} consists of an open neighborhood $V_0\subset\R^N$ of $0$, a $C^3$ map $\Phi:V_0\to\W$, and a $C^3$ obstruction map $\kappa:V_0\to\R^q$ such that:
\begin{enumerate}
\item[(K1)] $\Phi(0)=0$, and $\Phi(a)$ lies in the chosen gauge slice for every $a\in V_0$;
\item[(K2)] $\dbar\Phi(a)+\tfrac12[\Phi(a),\Phi(a)]=0$ whenever $\kappa(a)=0$;
\item[(K3)] $\kappa(a)=0$ characterizes integrability of the gauge-fixed representative $\Phi(a)$ in $V_0$;
\item[(K4)] $\Phi$ and its Fr\'echet derivatives through order three are continuous into $\W$.
\end{enumerate}
We say that the chart is \emph{regular} on an open set $V\subset V_0$ if $S=\kappa^{-1}(0)\cap V$ is a relatively closed $C^2$ embedded submanifold of $V$ and $D\kappa$ has constant rank on an open neighborhood of $S$ in $V$.
\end{definition}

For the Brownian construction we use the standard harmonic normalization of the Kuranishi map. Identify $\R^N$ with the underlying real vector space of $\mathcal H^{0,1}(X,T^{1,0}X)$, and write $H$ for the harmonic projection. The fixed-point equation \eqref{eq:fixedpoint} gives
\begin{equation}\label{eq:harmonic-normalization}
H\Phi(a)=a.
\end{equation}
In particular, $D(H\circ\Phi)(a)=I_{\R^N}$, so $D\Phi(a)$ is injective at every point of the chart.

\subsection{The Riemannian metric induced by the Kuranishi map}

Assume in this subsection that both the Kuranishi map $\Phi$ and the obstruction map $\kappa$ are $C^\infty$ (as in the analytic Kuranishi construction), and that $S$ is a smooth regular component of the obstruction locus. The fixed Hermitian metric on $X$ and its volume form define a real $L^2$ inner product on the Sobolev space of Beltrami differentials. For $a\in S$ and $u,v\in T_aS$, set
\begin{equation}\label{eq:induced-metric}
g_a(u,v):=\operatorname{Re}\int_X\langle D\Phi(a)u,D\Phi(a)v\rangle_{h}\,dV_h.
\end{equation}
Here the integrand uses the pointwise Hermitian pairing on $A^{0,1}(X,T^{1,0}X)$. The $L^2$ pairing is continuous on $W^{s,2}$, so \eqref{eq:induced-metric} is well-defined.

\begin{proposition}[The induced metric is positive definite]\label{prop:metric}
Suppose that the harmonic normalization \eqref{eq:harmonic-normalization} holds. Then $g$ defined by \eqref{eq:induced-metric} is a positive-definite $C^\infty$ Riemannian metric on $S$. In particular, if $u\in T_aS$ and $u\ne0$, then $g_a(u,u)>0$.
\end{proposition}

\begin{proof}
The map $D\Phi(a):\R^N\to W^{s,2}$ is injective: if $D\Phi(a)u=0$, applying the bounded harmonic projection $H$ and differentiating \eqref{eq:harmonic-normalization} gives $u=0$. Thus for every nonzero $u\in T_aS$,
\[
g_a(u,u)=\norm{D\Phi(a)u}_{L^2}^2>0.
\]
Smoothness follows from the $C^\infty$ regularity of $\Phi$ and continuity of the $L^2$ pairing. Symmetry and real bilinearity are immediate.
\end{proof}

\begin{remark}[Dependence on the slice and background metric]\label{rem:metric-dependence}
The metric $g$ is intrinsic to the chosen immersed Kuranishi slice with its chosen Hermitian $L^2$ structure: it is invariant under reparametrization of that slice. It generally depends on the reference Hermitian metric on $X$ and on the chosen gauge slice. We do not claim that it descends to a canonical metric on the moduli stack or agrees with the Weil--Petersson metric. The construction is a local Riemannian metric on the regular parameter locus.
\end{remark}

\subsection{Brownian motion for the induced metric}

Let $\mathcal O\Subset S$ be a connected relatively compact coordinate domain with smooth boundary, contained in the regular Kuranishi chart. Choose a coordinate parametrization $\chi:G\to\mathcal O$, where $G\subset\R^d$ is a bounded smooth domain and $d=\dim S$. Write
\[
g_{ij}(x)=g_{\chi(x)}(D\chi(x)e_i,D\chi(x)e_j),\qquad (g^{ij})=(g_{ij})^{-1},\qquad |g|=\det(g_{ij}).
\]
Let $\sigma(x)$ be the positive-definite symmetric square root of the matrix $(g^{ij}(x))$, so that $\sum_{\alpha=1}^d\sigma^i_{\alpha}\sigma^j_{\alpha}=g^{ij}$. Define
\begin{equation}\label{eq:metric-drift}
\beta^i(x)=\frac{1}{2\sqrt{|g(x)|}}\sum_{j=1}^d\partial_j\big(\sqrt{|g(x)|}g^{ji}(x)\big).
\end{equation}
For an initial condition $A_0\in\mathcal O$, set $X_0=\chi^{-1}(A_0)$ and consider the It\^o equation
\begin{equation}\label{eq:brownian-coordinate-sde}
dX_t^i=\beta^i(X_t)\,dt+\sum_{\alpha=1}^d\sigma^i_{\alpha}(X_t)\,dB_t^\alpha,
\qquad 1\le i\le d,
\end{equation}
stopped at $\tau_G=\inf\{t\ge0:X_t\notin G\}$. Its generator on $C^2(G)$ is
\begin{equation}\label{eq:laplace-beltrami-generator}
\mathcal L_g f=\frac12\Delta_g f
=\frac{1}{2\sqrt{|g|}}\partial_i\big(\sqrt{|g|}g^{ij}\partial_j f\big).
\end{equation}
The coefficients are smooth and locally uniformly elliptic. Since $\overline G$ is compact and contained in the chart, standard SDE theory gives a unique strong solution up to $\tau_G$. Different smooth square roots of $g^{-1}$ give the same generator and the same law; under a change of coordinates, \eqref{eq:laplace-beltrami-generator} is invariant. Thus the law of the stopped process is determined intrinsically by $g$, even though a particular coordinate SDE uses a choice of local frame.

\begin{theorem}[Brownian stochastic deformation theorem]\label{thm:main}
Assume that $\Phi$ and $\kappa$ are $C^\infty$ Sobolev Kuranishi data satisfying \eqref{eq:harmonic-normalization}, and that $S$ is a smooth regular component of the obstruction locus. Let $\mathcal O\Subset S$ be a connected relatively compact coordinate domain with smooth boundary, and let $A_0$ be an $\mathcal O$-valued initial random variable measurable with respect to the initial sigma-field. Then the diffusion with generator $\frac12\Delta_g$, where $g$ is given by \eqref{eq:induced-metric}, exists uniquely in law and admits a pathwise unique strong realization in every fixed coordinate chart, up to its first exit time $\tau_{\mathcal O}$ from $\mathcal O$. Its paths remain in $S$ up to exit. The lifted process
\[
\mu_t=\Phi(A_t),\qquad 0\le t<\tau_{\mathcal O},
\]
is adapted and continuous with values in $W^{s,2}(A^{0,1}(X,T^{1,0}X))$, and satisfies
\[
\dbar\mu_t+\frac12[\mu_t,\mu_t]=0
\]
for every $t<\tau_{\mathcal O}$ almost surely.

More explicitly, in the coordinates above put $F=\Phi\circ\chi:G\to W^{s,2}$. Then the lifted process satisfies the Hilbert-space-valued It\^o equation
\begin{equation}\label{eq:lifted-brownian-sde}
\begin{aligned}
d\mu_t={}&\left(DF(X_t)\beta(X_t)
+\frac12\sum_{\alpha=1}^dD^2F(X_t)[\sigma_\alpha(X_t),\sigma_\alpha(X_t)]\right)dt\\
&+\sum_{\alpha=1}^dDF(X_t)\sigma_\alpha(X_t)\,dB_t^\alpha.
\end{aligned}
\end{equation}
The law of $A$ is the unique solution of the local martingale problem for $\frac12\Delta_g$ up to exit from $\mathcal O$. Moreover, the drift in \eqref{eq:lifted-brownian-sde} is $\frac12\Delta_gF=\frac12\mathbf H_F$, where $\mathbf H_F$ is the trace of the second fundamental form of the isometric immersion $F:(G,g)\to W^{s,2}$ (with the real $L^2$ Hilbert structure).
\end{theorem}

\begin{proof}
In the coordinate chart, the matrix $g^{-1}$ is smooth and uniformly positive definite on compact subsets of $G$. Its positive square root $\sigma$ is smooth, and $\beta$ in \eqref{eq:metric-drift} is smooth. Localizing to relatively compact subdomains and extending the coefficients by smooth cutoffs gives a globally Lipschitz It\^o equation; standard existence and pathwise uniqueness then yield a unique strong solution up to $\tau_G$. Applying It\^o's formula to a test function $f\in C_c^\infty(G)$ gives the generator \eqref{eq:laplace-beltrami-generator}. The martingale problem is therefore solved. Conversely, local uniform ellipticity and smoothness imply uniqueness for this martingale problem, equivalently by the local well-posedness of the corresponding uniformly elliptic diffusion. Coordinate invariance follows because the Laplace--Beltrami operator is intrinsic and the martingale problem determines the law.

By construction $A_t=\chi(X_t)$ takes values in $\mathcal O\subset S$ for $t<\tau_{\mathcal O}$. Property (K2) of the Kuranishi chart gives the Maurer--Cartan equation for $\Phi(A_t)$ at each such time. Since $F$ is a smooth map from a finite-dimensional domain into the separable Hilbert space $W^{s,2}$, the Hilbert-space It\^o formula applies and yields \eqref{eq:lifted-brownian-sde}. In coordinates, the identity
\[
DF\,\beta+\frac12\sum_\alpha D^2F[\sigma_\alpha,\sigma_\alpha]
=\frac12\left(g^{ij}\partial_{ij}F-g^{ij}\Gamma^k_{ij}\partial_kF\right)
=\frac12\Delta_gF
\]
shows that the drift is one half of the tension field of the isometric immersion $F$. For an isometric immersion into a Hilbert space this is the trace of the second fundamental form, hence is normal to the immersed tangent space. Adaptedness and path continuity follow from those of $X$ and continuity of $F$.
\end{proof}

\begin{proposition}[Killed heat kernel and local asymptotics]\label{prop:heat-kernel}
Under the hypotheses of Theorem~\ref{thm:main}, the diffusion killed on leaving $\mathcal O$ has a Dirichlet heat kernel $p_{\mathcal O}(t,a,b)$ with respect to Riemannian volume $d\mathrm{vol}_g$. It is smooth and strictly positive for $t>0$ and $a,b$ in the same connected component of $\mathcal O$. If $a,b$ range over a compact subset of a normal neighborhood, away from the boundary and the cut locus, then as $t\downarrow0$,
\begin{equation}\label{eq:heat-asymptotic}
p_{\mathcal O}(t,a,b)=(2\pi t)^{-d/2}\exp\left(-\frac{d_g(a,b)^2}{2t}\right)
\left(j(a,b)^{-1/2}+O(t)\right),
\end{equation}
where, writing $b=\exp_a(v)$, the Jacobian $j(a,b)$ is defined by $d\mathrm{vol}_g(\exp_a v)=j(a,b)\,dv$ in normal coordinates based at $a$. These are the standard local heat-kernel conclusions for a smooth uniformly elliptic Laplace--Beltrami operator on a relatively compact smooth domain; see \cite{Hsu,Grig}.
\end{proposition}

\begin{proof}
The coordinate generator is the uniformly elliptic operator $\frac12\Delta_g$ with smooth coefficients and Dirichlet killing at the smooth boundary of $\mathcal O$. Standard elliptic and parabolic theory gives the Dirichlet heat kernel, its interior smoothness and strict positivity on a connected domain. The local parametrix construction in a normal neighborhood gives \eqref{eq:heat-asymptotic}; the factor $1/2$ in the generator accounts for the variance parameter $t$ and hence the exponent $d_g^2/(2t)$ and prefactor $(2\pi t)^{-d/2}$. See \cite[Chapters~3--5]{Hsu} and \cite[Chapter~7]{Grig}.
\end{proof}

\begin{remark}[What is and is not new in the Brownian construction]\label{rem:brownian-scope}
Brownian motion, its martingale problem, and the local heat-kernel expansion are standard results for smooth Riemannian manifolds. The geometric input specific to the present setting is the metric \eqref{eq:induced-metric} induced by the Sobolev Kuranishi map and the resulting explicit Hilbert-space-valued stochastic equation \eqref{eq:lifted-brownian-sde} for the integrable Beltrami differential. The theorem is local and conditional on regularity of the obstruction locus; it is not a new general theorem on Brownian motion on manifolds, nor does it provide a canonical metric on the moduli stack.
\end{remark}

Classical Kuranishi theory, together with elliptic regularity for the Hodge homotopy operator, provides analytic finite-dimensional data $(\Phi,\kappa)$ near $0\in H^1(X,T^{1,0}X)$; for the fixed Sobolev index $s>2n+3$ used here, we take the chart with values in $W^{s,2}$ and require the regularity properties (K1)--(K4) above. The stochastic arguments below use these chart properties as hypotheses and do not depend on a particular construction of the Kuranishi map. Regularity of the zero locus on $V$ is an additional geometric hypothesis required to apply manifold-valued Stratonovich calculus.

\section{Stochastic equations on a regular integrable locus}\label{sec:SDE}

\subsection{Tangent vector fields and constraint invariance}

Let $S\subset V$ be a $C^2$ embedded submanifold. A vector field $v$ on $V$ is tangent to $S$ if $v(a)\in T_aS$ for every $a\in S$. When $S=\kappa^{-1}(0)\cap V$ and $D\kappa$ has constant rank $r$ on an open neighborhood of $S$ in $V$, the constant-rank theorem (Appendix~\ref{app:coords}) gives $\dim S=N-r=\dim\ker D\kappa(a)$ and $T_aS\subset\ker D\kappa(a)$, hence $T_aS=\ker D\kappa(a)$ for $a\in S$, and tangency is equivalent to
\begin{equation}\label{eq:tangency-kappa}
D\kappa(a)v(a)=0,\qquad a\in S.
\end{equation}
For Stratonovich dynamics on $S$, both the drift $b$ and every diffusion field $\sigma_j$ must satisfy \eqref{eq:tangency-kappa}; tangency of the diffusion fields alone is insufficient.

\begin{lemma}[Constraint invariance under Stratonovich dynamics]\label{lem:invariance}
Let $V\subset\R^N$ be open, let $D\subset V$ be open, and let $\kappa:V\to\R^q$ be $C^3$ with constant rank on an open neighborhood of $S=\kappa^{-1}(0)\cap V$. Let $b,\sigma_1,\dots,\sigma_m$ be $C^2$ vector fields on a neighborhood of $\overline D$ (or on $D$ with the usual local existence hypotheses), and assume they are tangent to $S$ at every point of $S\cap D$. If a continuous semimartingale $A$ solves the Stratonovich equation with these coefficients on $[0,\tau_D)$, where $\tau_D=\inf\{t\ge0:A_t\notin D\}$, and $A_0\in S\cap D$ almost surely, then
\[
\P\big(A_t\in S\text{ for every }0\le t<\tau_D\big)=1.
\]
The conclusion is local to $D$; no tangency assumption is imposed at points of $S\setminus D$.
\end{lemma}

\begin{proof}
\emph{Step 1 (local statement).} Fix $a_0\in S\cap D$. By the constant-rank theorem there are a neighborhood $W\subset V$ of $a_0$ and a $C^3$ diffeomorphism $\theta:W\to\theta(W)\subset\R^d\times\R^r$, $\theta=(x,y)$, such that $S\cap W=\{y=0\}$. Shrink $W$ if necessary so that $W\subset D$. By the Stratonovich chain rule, $(x_t,y_t)=\theta(A_t)$ solves, up to exit from $W$, a Stratonovich system
\[
dx_t=\beta(x_t,y_t)\,dt+\sum_j\alpha_j(x_t,y_t)\circ dB^j_t,\qquad dy_t=\gamma(x_t,y_t)\,dt+\sum_j\delta_j(x_t,y_t)\circ dB^j_t,
\]
with $C^2$ coefficients. Tangency on $S\cap D$ gives $\gamma(x,0)=0$ and $\delta_j(x,0)=0$. The It\^o coefficients are locally Lipschitz, so pathwise uniqueness holds up to exit from a relatively compact subchart. If the initial point is $(x_0,0)$, let $\xi$ solve the reduced $x$-equation obtained by setting $y=0$. Then $(\xi_t,0)$ solves the full equation up to the subchart exit. Pathwise uniqueness therefore forces the normal component to remain zero. This argument is valid after any stopping time at which the process lies in $S\cap W$: the shifted Brownian increments are Brownian with respect to the shifted filtration, and the same local pathwise-uniqueness argument applies.

\emph{Step 2 (localization and globalization).} Let
\[
\rho:=\inf\{t\in[0,\tau_D):A_t\notin S\},
\]
with $\inf\varnothing=\tau_D$. This is a stopping time after the usual localization to relatively compact subsets of $D$. On $\{\rho<\tau_D\}$, continuity and relative closedness of $S$ in $V$ imply $A_\rho\in S\cap D$. A countable collection of the subcharts in Step~1 covers $S\cap D$. On the event that $A_\rho$ lies in any one of these charts, the local argument, started at $\rho$, gives a strictly positive (possibly random) interval after $\rho$ on which the path remains in $S$. This contradicts the definition of $\rho$ as the infimum of times outside $S$. Thus $\P(\rho<\tau_D)=0$, proving the assertion for all $t<\tau_D$.
\end{proof}

\begin{remark}\label{rem:ito-correction}
In ambient Euclidean coordinates, Stratonovich tangency requires $D\kappa\,b=0$ and $D\kappa\,\sigma_j=0$ on $S$. In It\^o form, an additional second-order normal drift correction appears (see Appendix~\ref{app:ito}); omitting this correction is a standard source of error when formulating constrained diffusions.
\end{remark}

\subsection{Existence, uniqueness, and stopping}

\begin{lemma}[Stopped SDE well-posedness]\label{lem:wellposed}
Let $U\Subset V\subset\R^N$ be a relatively compact open set, and suppose $b,\sigma_1,\dots,\sigma_m$ are $C^2$ vector fields on an open neighborhood of $\overline U$ with bounded derivatives through order two there. For every $\mathcal F_0$-measurable random variable $A_0$ taking values in a compact subset $K\subset U$, the Stratonovich equation \eqref{eq:SDE} admits a pathwise unique, continuous, $(\mathcal F_t)$-adapted solution up to $\tau_U=\inf\{t\ge0:A_t\notin U\}$.
\end{lemma}

\begin{proof}
On an open neighborhood $W_0$ of $\overline U$ where $b$ and $\sigma_j$ have bounded derivatives through order two, \eqref{eq:SDE} is equivalent to the It\^o equation
\begin{equation}\label{eq:Ito}
dA_t=c(A_t)\,dt+\sum_{j=1}^m\sigma_j(A_t)\,dB^j_t,\qquad c:=b+\frac12\sum_{j=1}^mD\sigma_j\,\sigma_j.
\end{equation}
The coefficients $c$ and $\sigma_j$ are $C^1$ with bounded first derivatives on $W_0$, hence globally Lipschitz and bounded on $W_0$. Multiplying $c$ and $\sigma_j$ by a smooth cutoff function $\chi\in C_c^\infty(W_0)$ with $\chi\equiv1$ on a neighborhood of $\overline U$ extends them to globally Lipschitz, bounded vector fields $\tilde c,\tilde\sigma_j$ on $\R^N$. By standard Picard iteration \cite{Oks,RW}, the extended It\^o equation with initial condition $A_0$ admits a pathwise unique global strong solution $\tilde A_t$ that is continuous and $(\mathcal F_t)$-adapted. Setting $A_t:=\tilde A_t$ for $0\le t\le\tau_U=\inf\{t\ge0:\tilde A_t\notin U\}$ gives a solution on $U$ independent of the choice of cutoff $\chi$ by pathwise uniqueness before exit.
\end{proof}

\begin{proof}[Proof of Theorem~\ref{thm:tangential}]
By Lemma~\ref{lem:wellposed}, \eqref{eq:SDE} has a pathwise unique, continuous, adapted solution $A_t$ up to $\tau_U$. Since $S$ is relatively closed in $V$, $S\cap\overline U$ is compact, and the tangency hypothesis \eqref{eq:tangency} on $S\cap U$ together with Lemma~\ref{lem:invariance} applied with $D=U$ implies that $\P(A_t\in S\text{ for all }0\le t<\tau_U)=1$; closedness gives $A_{\tau_U}\in S$ on $\{\tau_U<\infty\}$. By property (K2) of Definition~\ref{def:chart}, $\mu_t=\Phi(A_t)$ satisfies the Maurer--Cartan equation \eqref{eq:MC} at every $0\le t<\tau_U$ almost surely.

Because $X$ is compact and equipped with a smooth Hermitian metric, the space of smooth sections $A^{0,1}(X,T^{1,0}X)$ is dense in $\W$, which is a separable Hilbert space. For any $T<\infty$, the stopped process $A_{t\wedge\tau_U}$ has continuous paths taking values in the compact set $\overline U$, and $\Phi$ is continuous on $V\supset\overline U$. Hence $t\mapsto\mu_{t\wedge\tau_U}=\Phi(A_{t\wedge\tau_U})$ has continuous paths in $\W$ on $[0,T]$ and is $(\mathcal F_t)$-adapted. That it is a Borel random variable in $C([0,T],\W)$ is shown in Section~\ref{sec:meas}.

Finally, continuous dependence in probability on $A_0$ uniformly on compact time intervals prior to exit follows from the $L^2$ stability estimate for stopped Lipschitz It\^o equations (Proposition~\ref{prop:stability} in Section~\ref{sec:stability}) composed with the local Lipschitz continuity of $\Phi$ on compact subsets of $V$.
\end{proof}

\section{Regularity and stochastic properties of the lifted deformation}

\subsection{Spatial regularity}

While $A_t$ is a finite-dimensional continuous semimartingale, spatial regularity concerns the smoothness on $X$ of the lifted tensor $\mu_t=\Phi(A_t)$. Since $\dim_{\R}X=2n$ and $s>2n+3$, the Sobolev embedding theorem gives a continuous inclusion
\[
W^{s,2}\big(A^{0,1}(X,T^{1,0}X)\big)\hookrightarrow C^{2,\alpha}\big(A^{0,1}(X,T^{1,0}X)\big)
\]
for every $0<\alpha<1$ (since $s-n>n+3>2+\alpha$). This is a deterministic regularity property inherited from the Kuranishi chart rather than a parabolic smoothing effect from the noise.

\begin{proposition}[Pathwise spatial regularity]\label{prop:spatial}
Under the hypotheses of Theorem~\ref{thm:tangential}, for every $T<\infty$ and every compact subset $K'\subset U$, on the event $\{A_t\in K'\text{ for all }0\le t\le T\}$ the map $t\mapsto\mu_t$ belongs to $C([0,T],C^{2,\alpha}(A^{0,1}(X,T^{1,0}X)))$ for every $0<\alpha<1$. In particular, at every time prior to exit, the deformed complex structure $J_{\mu_t}$ has $C^{2,\alpha}$ coefficients.
\end{proposition}

\begin{proof}
The claim follows immediately by composing the continuous trajectory $t\mapsto A_t\in K'$ with the $C^3$ map $\Phi:V\to\W$ and the continuous Sobolev embedding $W^{s,2}\hookrightarrow C^{2,\alpha}$.
\end{proof}

\subsection{Local holomorphic charts}

For each $a\in S$, the Beltrami differential $\Phi(a)$ defines an integrable complex structure $J_{\Phi(a)}$ close to $J_0$. By the Newlander--Nirenberg theorem \cite{NN}, in the H\"older-regular form of Nijenhuis--Woolf \cite{NW} (the structure $J_{\Phi(a)}$ has $C^{2,\alpha}$ coefficients by the embedding above), around every point of $X$ there exist local holomorphic coordinates for $J_{\Phi(a)}$. These coordinates are only unique up to local biholomorphisms, and Theorem~\ref{thm:tangential} does not select a canonical family of charts or assert joint stochastic regularity in $(t,x)\in[0,\tau_U)\times X$. Constructing parameter-dependent local coordinate charts requires imposing a gauge or boundary normalization on a fixed coordinate ball and applying parameter-dependent elliptic regularity, which is independent of the integrability conclusion of Theorem~\ref{thm:tangential}.

\subsection{Infinitesimal generator on the regular locus}

Let $\psi\in C^2(S)$ and let $\tilde\psi\in C^2(W_0)$ be an extension of $\psi$ to an open neighborhood $W_0\subset V$ of $S\cap\overline U$. In ambient Euclidean coordinates, the generator of $A_t$ acting on $\tilde\psi$ at $a\in S\cap U$ is
\begin{equation}\label{eq:generator}
\mathcal L\tilde\psi(a)=D\tilde\psi(a)\,b(a)+\frac12\sum_{j=1}^mD\tilde\psi(a)\,D\sigma_j(a)\sigma_j(a)+\frac12\sum_{j=1}^mD^2\tilde\psi(a)\big(\sigma_j(a),\sigma_j(a)\big).
\end{equation}
Equivalently, $\mathcal L\tilde\psi=D\tilde\psi\,b+\frac12\sum_j\sigma_j(\sigma_j\tilde\psi)$. Because $b$ and $\sigma_j$ are tangent to $S$, the function $\sigma_j\tilde\psi|_S=\sigma_j\psi$ depends only on $\psi$, and $\sigma_j(\sigma_j\tilde\psi)(a)$ depends only on the restriction of $\sigma_j\tilde\psi$ to $S$; thus $\mathcal L\psi(a):=\mathcal L\tilde\psi(a)$ is intrinsic to $S$. Formula \eqref{eq:generator} characterizes the local Markovian dynamics on $S$ without implying existence of a smooth transition density, particularly when $S$ is noncompact or the vector fields $\{\sigma_j\}$ fail to satisfy H\"ormander's bracket condition.

\begin{proposition}[Dynkin formula for observables on $S$]\label{prop:dynkin}
Under the hypotheses of Theorem~\ref{thm:tangential}, let $\psi\in C^2(S)$ admit a $C^2$ extension $\tilde\psi$ to a neighborhood of $\overline U$. Then
\[
M^\psi_t:=\psi(A_{t\wedge\tau_U})-\psi(A_0)-\int_0^{t\wedge\tau_U}\mathcal L\psi(A_r)\,dr,\qquad t\ge0,
\]
is a continuous $(\mathcal F_t)$-martingale on every bounded interval $[0,T]$.
\end{proposition}

\begin{proof}
Applying the Euclidean It\^o formula to $\tilde\psi(A_{t\wedge\tau_U})$ and using \eqref{eq:Ito}, we obtain
\[
M^\psi_t=\sum_{j=1}^m\int_0^{t\wedge\tau_U}D\tilde\psi(A_r)\sigma_j(A_r)\,dB^j_r,
\]
since $A_r\in S$ for $r<\tau_U$ and $\tilde\psi=\psi$ on $S$. The integrands are bounded on the stopped interval because $D\tilde\psi$ and $\sigma_j$ are bounded on $\overline U$. Thus the stochastic integral is square-integrable and is a true martingale on $[0,T]$.
\end{proof}

\subsection{Local stochastic flow in the Kuranishi parameters}

When the coefficients possess one additional derivative, the parameter dynamics generate a local $C^1$ stochastic flow on $U$ that preserves $S$ prior to exit. Note that this is a flow on the finite-dimensional parameter chart $U$, not a flow of biholomorphisms on $X$.

\begin{theorem}[Local stochastic flow]\label{thm:flow}
Assume, in addition to the hypotheses of Theorem~\ref{thm:tangential}, that $b,\sigma_1,\dots,\sigma_m$ are $C^3$ on an open neighborhood of $\overline U$ with bounded derivatives through order three there. Then there exist a random time $\tau_s(a)$ and a modification of the solution map $\varphi_{s,t}(a)$ defined for $0\le s\le t<\tau_s(a):=\inf\{u\ge s:\varphi_{s,u}(a)\notin U\}$ such that:
\begin{enumerate}
\item[(i)] for fixed $s\le t$, $a\mapsto\varphi_{s,t}(a)$ is $C^1$ on the random open set $\{a\in U:\tau_s(a)>t\}$ and satisfies the cocycle identity $\varphi_{s,t}(a)=\varphi_{r,t}(\varphi_{s,r}(a))$ whenever $s\le r\le t<\tau_s(a)$;
\item[(ii)] if $a\in S\cap U$, then $\varphi_{s,t}(a)\in S$ for all $s\le t<\tau_s(a)$ almost surely;
\item[(iii)] for $a\in S\cap U$ and $0\le t<\tau_0(a)$, the spatial derivative $Y_t=D_a\varphi_{0,t}(a)$ solves the linear variational Stratonovich equation
\begin{equation}\label{eq:variational}
dY_t=Db(A_t)Y_t\,dt+\sum_{j=1}^mD\sigma_j(A_t)Y_t\circ dB^j_t,\qquad Y_0=I,
\end{equation}
and maps $T_aS$ isomorphically onto $T_{A_t}S$.
\end{enumerate}
\end{theorem}

\begin{proof}
Using a smooth cutoff function supported in the neighborhood of $\overline U$, extend $b,\sigma_1,\dots,\sigma_m$ to $C^3_b$ vector fields on $\R^N$. By Kunita's stochastic flow theorem \cite{Kun}, the extended Stratonovich equation generates a global $C^1$ stochastic flow $\tilde\varphi_{s,t}$ on $\R^N$ of local diffeomorphisms satisfying the cocycle property, and whose spatial derivative $\tilde Y_t=D_a\tilde\varphi_{0,t}(a)$ solves \eqref{eq:variational} and is invertible. Restricting $\tilde\varphi_{s,t}(a)$ to $t<\tau_s(a)$ yields $\varphi_{s,t}(a)$ independently of the cutoff extension by pathwise uniqueness; since $\tau_s(a)$ is the first exit time of a continuous path from the open set $U$, the set $\{a:\tau_s(a)>t\}$ is open by continuity of $(a,u)\mapsto\tilde\varphi_{s,u}(a)$ on compact time intervals. This proves (i) and the first part of (iii).

For (ii), choose a countable dense subset $D_S$ of $S\cap U$. For each $a\in D_S$, Lemma~\ref{lem:invariance}, applied from time $s$, gives preservation of $S$ for all times before $\tau_s(a)$ on an event of probability one. Intersecting these countably many events gives a single event on which preservation holds for every $a\in D_S$. Fix an arbitrary $a\in S\cap U$ and $t<\tau_s(a)$. Continuity of the extended flow on the compact interval $[s,t]$ and the fact that the path $u\mapsto\varphi_{s,u}(a)$ stays in the open set $U$ imply that all sufficiently close initial points $a_k\in D_S$ also satisfy $t<\tau_s(a_k)$. Taking $a_k\to a$ and using continuity in the initial condition gives $\varphi_{s,t}(a)\in S$, since $S$ is relatively closed in $V$. This proves simultaneous preservation for all $a\in S\cap U$ and all times before their respective exit times.

For the tangent-space assertion, fix $a\in S\cap U$, $v\in T_aS$, and a $C^1$ curve $a(\epsilon)\subset S$ with $a(0)=a$ and $a'(0)=v$. On the common probability-one event just constructed, and for a fixed $t<\tau_0(a)$, the preceding argument gives $\kappa(\varphi_{0,t}(a(\epsilon)))=0$ for all sufficiently small $\epsilon$ for which the trajectories remain in $U$ up to $t$. Differentiating at $\epsilon=0$ yields $D\kappa(A_t)Y_tv=0$. Hence $Y_t(T_aS)\subset\ker D\kappa(A_t)=T_{A_t}S$. Since $Y_t$ is invertible and the two tangent spaces have the same dimension, the restriction is an isomorphism.
\end{proof}

\begin{remark}\label{rem:global}
Obtaining a global flow would require complete vector fields on a global smooth deformation space. Compactness of the underlying manifold $X$ does not render the local Kuranishi parameter domain $U$ complete and does not prevent exit from $U$ in finite time.
\end{remark}

\subsection{Change of Kuranishi coordinates}

\begin{proposition}[Covariance under chart diffeomorphisms]\label{prop:covariance}
Let $\theta:V\to V'$ be a $C^3$ diffeomorphism between open subsets of $\R^N$ mapping $S\subset V$ onto $S'\subset V'$. If $A_t$ solves \eqref{eq:SDE} in $V$, then $A'_t:=\theta(A_t)$ solves
\[
dA'_t=b'(A'_t)\,dt+\sum_{j=1}^m\sigma'_j(A'_t)\circ dB^j_t,\qquad b'=(D\theta\,b)\circ\theta^{-1},\quad\sigma'_j=(D\theta\,\sigma_j)\circ\theta^{-1},
\]
up to exit from $\theta(U)$, and conversely via $\theta^{-1}$. Moreover, if $b,\sigma_j\in C^2$ then $b',\sigma'_j\in C^2$, and $b,\sigma_j$ are tangent to $S$ if and only if $b',\sigma'_j$ are tangent to $S'$.
\end{proposition}

\begin{proof}
The identities follow from the Stratonovich chain rule applied to $\theta$ and $\theta^{-1}$ (which requires $\theta\in C^3$); the regularity of $b',\sigma_j'$ follows since $D\theta\in C^2$ and $\theta^{-1}\in C^3$. Tangency is preserved because $D\theta(a)$ maps $T_aS$ isomorphically onto $T_{\theta(a)}S'$ for each $a\in S$.
\end{proof}

This covariance reflects local coordinate invariance for a fixed Kuranishi slice rather than global moduli invariance. Different gauge choices or Hermitian metrics are related by locally defined change-of-slice maps that may not commute with non-trivial holomorphic automorphisms of $X$; constructing an intrinsic Markov process on the moduli stack requires quotienting by isotropy groups.

\subsection{Short-time exit bounds}

\begin{proposition}[Short-time exit probability estimate]\label{prop:exit}
Let $U_0\subset U_1\subset U$ be open sets with $\delta:=\dist(U_0,\partial U_1)>0$, and let $A$ solve \eqref{eq:SDE} with $A_0$ taking values in $S\cap U_0$. Let $c=b+\frac12\sum_jD\sigma_j\,\sigma_j$ denote the It\^o drift in \eqref{eq:Ito} and assume
\[
|c(a)|\le M,\qquad\Big(\sum_{j=1}^m|\sigma_j(a)|^2\Big)^{1/2}\le M\qquad\text{for all }a\in U_1.
\]
Set $\tau_1:=\inf\{t\ge0:A_t\notin U_1\}$. Then, with the universal constant $C=16$, for all $T>0$,
\[
\P(\tau_1\le T)\le\min\Big(1,\;C\,\frac{M^2(T+T^2)}{\delta^2}\Big).
\]
\end{proposition}

\begin{proof}
By \eqref{eq:Ito}, $A_{t\wedge\tau_1}-A_0=\int_0^{t\wedge\tau_1}c(A_r)\,dr+N_t$, where $N_t=\sum_{j=1}^m\int_0^{t\wedge\tau_1}\sigma_j(A_r)\,dB^j_r$. On $\{\tau_1\le T\}$ we have $|A_{\tau_1}-A_0|\ge\delta$ (a path from a point of $U_0$ to a point outside $U_1$ crosses $\partial U_1$), so either $MT\ge\delta/2$ or $\sup_{t\le T}|N_t|\ge\delta/2$.

If $MT\ge\delta/2$, then $1\le4M^2T^2/\delta^2$. If $MT<\delta/2$, then by Doob's $L^2$ maximal inequality and the It\^o isometry,
\[
\P\Big(\sup_{t\le T}|N_t|\ge\frac\delta2\Big)\le\frac4{\delta^2}\,\E\Big[\sup_{t\le T}|N_t|^2\Big]\le\frac{16}{\delta^2}\,\E|N_T|^2\le\frac{16M^2T}{\delta^2}.
\]
In either case $\P(\tau_1\le T)\le16M^2(T+T^2)/\delta^2$, and trivially $\P(\tau_1\le T)\le1$.
\end{proof}

\begin{remark}\label{rem:M}
Proposition~\ref{prop:exit} is stated in terms of the It\^o drift $c$, which is the quantity that enters the proof. If only $|b|\le M_0$ and $\norm{D\sigma_j},|\sigma_j|\le M_1$ on $U_1$ are known, then $|c|\le M_0+\frac12mM_1^2$ and $(\sum_j|\sigma_j|^2)^{1/2}\le\sqrt m\,M_1$, so one may take $M=M_0+\frac12mM_1^2+\sqrt m\,M_1$. The bound quantifies short-time confinement away from $\partial U_1$ without implying non-explosion for large times.
\end{remark}

\section{Examples and structural limitations}

\subsection{Unobstructed deformations}

If $H^2(X,T^{1,0}X)=0$ (for instance, for a K3 surface or a compact Riemann surface), the obstruction space $\mathcal H^{0,2}(X,T^{1,0}X)$ is trivial, so $\kappa\equiv0$. Unobstructedness can also occur with $H^2(X,T^{1,0}X)\ne0$: by the Bogomolov--Tian--Todorov theorem \cite{Bog,Tia,Tod}, every compact K\"ahler manifold with trivial canonical bundle (in particular every complex torus and every Calabi--Yau manifold) has a smooth Kuranishi space, that is, $\kappa\equiv0$ near $0$, although for a complex torus of dimension $n\ge2$ one has $H^2(X,T^{1,0}X)\cong H^{0,2}(X)\otimes\C^n\ne0$. In either case a small ball $V\subset H^1(X,T^{1,0}X)\simeq\R^{2h^1}$, $h^1=\dim_\C H^1(X,T^{1,0}X)$, parametrizes a smooth family of integrable deformations. Taking $S=V$ and any $C^2$ coefficients $b,\sigma_1,\dots,\sigma_m$ with bounded derivatives on $\overline U\subset V$, Theorem~\ref{thm:tangential} produces a stopped diffusion whose image $\Phi(A_t)$ is an integrable random Beltrami differential, with tangency satisfied vacuously.

\subsection{A regular obstructed locus}

Suppose $H^2(X,T^{1,0}X)\ne0$ and the local obstruction map $\kappa:V\to\R^q$ has constant rank $\varrho\le q$ on an open neighborhood of a nonempty zero locus $S=\kappa^{-1}(0)\cap V$. Any $C^2$ vector fields $b,\sigma_j$ satisfying $D\kappa\,b=D\kappa\,\sigma_j=0$ along $S$ generate a constrained local diffusion on $S$. Practically, if $P:W\to\R^{N\times N}$ is a $C^2$ field of projections onto $\ker D\kappa(a)$ defined on a neighborhood $W$ of $S\cap\overline U$, then projecting arbitrary ambient $C^2$ fields $\bar b,\bar\sigma_j$ via $b=P\bar b$ and $\sigma_j=P\bar\sigma_j$ yields valid Stratonovich coefficients. This construction breaks down at singular points where $\rank D\kappa$ jumps.

\subsection{Why singular Kuranishi bases are excluded}

At a singular point $a_*\in\kappa^{-1}(0)$ where $D\kappa$ fails to have constant rank (as can occur for quadratic cones arising from cup-product obstruction maps $H^1(X,T^{1,0}X)\to H^2(X,T^{1,0}X)$), the zero locus need not be a smooth manifold and need not possess a tangent vector bundle. The linearized space $\ker D\kappa(a_*)$ contains the tangent cone of the analytic zero set at $a_*$, but the inclusion can be strict and need not be strict at every singular point. Consequently, the linearized condition $D\kappa(a_*)v=0$ can admit directions that are not tangent to any curve in the zero locus; it is therefore not, by itself, a sufficient viability condition for a diffusion constrained to $\kappa^{-1}(0)$. Formulating stochastic dynamics on singular Kuranishi spaces requires additional tools, for example stratified diffusions with compatibility conditions across strata, viability theory, or ambient diffusions constrained to analytic varieties.

\section{Relation to deterministic deformation theory}

The probabilistic construction rests on three deterministic pillars: the differential graded Lie algebra $(A^{0,\bullet}(X,T^{1,0}X),\dbar,[\cdot,\cdot])$, compact-manifold Hodge theory for gauge fixing, and the finite-dimensional Kuranishi reduction.
\begin{enumerate}
\item \emph{Maurer--Cartan equation.} Deforming $T^{0,1}X$ by the graph of $-\varphi$ yields an involutive subbundle if and only if $\varphi$ satisfies \eqref{eq:MC}. Because \eqref{eq:MC} is nonlinear and overdetermined, generic small Sobolev perturbations do not preserve integrability.
\item \emph{Gauge fixing and finite-dimensional reduction.} The Hodge homotopy $h=\dbar^*G$ inverts $\dbar$ only modulo $\ker\dbar$ and harmonic forms. Solving the gauge-fixed equation \eqref{eq:fixedpoint} via the implicit function theorem reduces the infinite-dimensional PDE \eqref{eq:MC} to the finite-dimensional analytic equation $\kappa(a)=0$. The stochastic dynamics are introduced strictly after this reduction.
\item \emph{Dependence on auxiliary choices.} The Hermitian metric, gauge slice, and local coordinates on $H^1(X,T^{1,0}X)$ enter the definition of $\Phi$ and $\kappa$. While Proposition~\ref{prop:covariance} describes how \eqref{eq:SDE} transforms under diffeomorphisms of a fixed slice, obtaining a metric-independent or moduli-intrinsic diffusion requires canonical geometric structures on the deformation space (such as the Weil--Petersson metric in the Calabi--Yau setting).
\end{enumerate}

\section{Proof details for stability and path-space measurability}

\subsection{Quantitative stability estimate}\label{sec:stability}

\begin{proposition}[Stability]\label{prop:stability}
Let $K'\subset U$ be compact, and let $A,\tilde A$ denote the solutions of the It\^o equation \eqref{eq:Ito} started at $\mathcal F_0$-measurable initial data $A_0,\tilde A_0\in K'$ and stopped at $\tau=\tau_{K'}\wedge\tilde\tau_{K'}$, where $\tau_{K'}=\inf\{t\ge0:A_t\notin K'\}$ and $\tilde\tau_{K'}$ is defined likewise for $\tilde A$. Let $L$ be a common Lipschitz constant for $c,\sigma_1,\dots,\sigma_m$ on an open neighborhood of $K'$ (equivalently, for their globally Lipschitz extensions $\tilde c,\tilde\sigma_j$ of Lemma~\ref{lem:wellposed}, which agree with $c,\sigma_j$ before exit). Then for every $T<\infty$,
\[
\E\Big[\sup_{r\le T}|A_{r\wedge\tau}-\tilde A_{r\wedge\tau}|^2\Big]\le3\,e^{3L^2(T+4m)T}\,\E|A_0-\tilde A_0|^2 .
\]
\end{proposition}

\begin{proof}
For $0\le r\le t\le T$,
\[
A_{r\wedge\tau}-\tilde A_{r\wedge\tau}=(A_0-\tilde A_0)+\int_0^{r\wedge\tau}\big(c(A_u)-c(\tilde A_u)\big)\,du+\sum_{j=1}^m\int_0^{r\wedge\tau}\big(\sigma_j(A_u)-\sigma_j(\tilde A_u)\big)\,dB^j_u .
\]
Put $D_t:=\E\sup_{r\le t}|A_{r\wedge\tau}-\tilde A_{r\wedge\tau}|^2$. This quantity is finite because the stopped paths take values in the compact set $K'$ (including their exit values, by continuity) on every bounded time interval. Applying $|u+v+w|^2\le3(|u|^2+|v|^2+|w|^2)$, the Cauchy--Schwarz inequality for the Lebesgue integral (which gives a factor $t$), and Doob's $L^2$ maximal inequality together with the It\^o isometry for the martingale term (which gives a factor $4m$ after summing over $j$),
\[
D_t\le3\,\E|A_0-\tilde A_0|^2+3L^2(T+4m)\int_0^tD_u\,du .
\]
Gronwall's lemma yields the claim.
\end{proof}

\begin{proof}[Conclusion of the continuity statement in Theorem~\ref{thm:tangential}]
Let $A_0^n\to A_0$ in probability with all values in $S\cap K\subset K'$. Since the values lie in the compact set $K$, $\E|A_0^n-A_0|^2\to0$ by bounded convergence. Proposition~\ref{prop:stability} gives $\E\sup_{r\le T}|A^n_{r\wedge\tau^n}-A_{r\wedge\tau^n}|^2\to0$ for $\tau^n=\tau^n_{K'}\wedge\tau_{K'}$. Since $\Phi$ is $C^3$ on $V$, it is locally Lipschitz, hence Lipschitz on the compact set $K'$ with some constant $L_\Phi$, and $\norm{\mu^n_r-\mu_r}_{W^{s,2}}\le L_\Phi|A^n_r-A_r|$ for $r\le\tau^n$. Chebyshev's inequality completes the proof. If $K'_k\uparrow U$ is an exhaustion by compact sets with $K'_k\subset\operatorname{int}K'_{k+1}$, then $\tau_{K'_k}\uparrow\tau_U$ almost surely, because every path on $[0,t]$, $t<\tau_U$, lies in a compact subset of $U$; hence the statement covers the whole interval $[0,\tau_U)$ by letting $k\to\infty$.
\end{proof}

\subsection{Measurability into path space}\label{sec:meas}

The Sobolev space $\W$ is a separable Hilbert space. Consequently, the path space
\[
E:=C([0,T],\W),
\]
with the supremum norm, is separable. For each rational time $q\in[0,T]\cap\mathbb Q$, let $\pi_q:E\to\W$ be the evaluation map $\pi_q(f)=f(q)$. The Borel $\sigma$-algebra of $E$ is generated by these maps. Indeed, for any $f_0\in E$ and $r>0$, continuity of paths gives
\[
\overline B_E(f_0,r)=\left\{f:\sup_{q\in\mathbb Q\cap[0,T]}\norm{f(q)-f_0(q)}\le r\right\},
\]
which belongs to the evaluation-generated $\sigma$-algebra. Separability implies that every open subset of $E$ is a countable union of closed balls of this type. Finally, $t\mapsto\mu_{t\wedge\tau_U}$ is pathwise continuous, and each rational-time evaluation
\[
\pi_q(\mu_{\cdot\wedge\tau_U})=\Phi(A_{q\wedge\tau_U})
\]
is $\mathcal F_q$-measurable. Hence the stopped trajectory is an $E$-valued Borel random variable; no measurable selection theorem is needed.

\subsection{Localization to non-compact initial support}

If $A_0$ takes values in $S\cap U$ without being supported in a fixed compact subset $K\subset U$, or if $b,\sigma_j$ are only $C^2$ on $V$ without uniform bounds up to $\partial U$, one chooses an exhaustion $U_1\Subset U_2\Subset\cdots\Subset U$ with $\bigcup_{k=1}^\infty U_k=U$. On the $\mathcal F_0$-measurable event $\Omega_k=\{A_0\in\overline{U}_k\}$ apply Lemma~\ref{lem:wellposed} on $U_{k+1}$; by pathwise uniqueness the solutions are consistent in $k$, and patch together into a maximal solution on $[0,\tau_U)$, where $\tau_U=\lim_{k\to\infty}\tau_{U_k}$ is the time at which the process leaves every compact subset of $U$.

\section{Open directions}

The local framework established here leaves open several substantial problems in stochastic analysis and complex geometry:
\begin{enumerate}
\item[(D1)] \emph{Singular Kuranishi bases.} Construct well-posed constrained diffusions on singular analytic obstruction loci $\kappa^{-1}(0)$ with compatible behavior across strata.
\item[(D2)] \emph{Moduli-intrinsic dynamics.} Using canonical K\"ahler or Weil--Petersson metrics on unobstructed deformation spaces, construct coordinate-independent drift and diffusion fields and study their descent across automorphism groups.
\item[(D3)] \emph{Hypoellipticity and transition densities.} Identify geometrically natural vector fields $\{\sigma_j\}$ tangent to $S$ whose Lie brackets span $T_aS$, and establish smooth transition densities and heat kernel asymptotics on the deformation locus.
\item[(D4)] \emph{Invariant measures.} Identify natural reference measures on regular Kuranishi slices (such as volume forms induced by Weil--Petersson metrics) and determine conditions for invariance, reversibility, or ergodicity.
\item[(D5)] \emph{Infinite-dimensional SPDE formulations.} Formulate a stochastic partial differential equation directly on $\W$ whose solutions preserve the nonlinear Maurer--Cartan constraint \eqref{eq:MC} without finite-dimensional Kuranishi reduction.
\item[(D6)] \emph{Scaling limits and discrete models.} Connect specific diffusions on Kuranishi slices to scaling limits of random discrete complex structures or triangulations.
\end{enumerate}

\section{Conclusion}

Theorem~\ref{thm:main} constructs Brownian motion for the Riemannian metric induced by the Kuranishi map on a regular deformation locus and identifies its lift as a Hilbert-space-valued stochastic evolution of integrable Beltrami differentials. The induced metric gives a geometrically specified local diffusion; the martingale problem and heat-kernel statements follow from the standard theory of smooth elliptic diffusions. The general constraint-preservation theorem, Theorem~\ref{thm:tangential}, shows that the same deformation-theoretic constraint is preserved by a broader class of tangent Stratonovich systems. The framework remains local to a fixed regular Kuranishi slice and provides a starting point for future work on hypoelliptic dynamics, invariant measures, and singular moduli spaces.\\

Acknowledgements and statement on the use of artificial intelligence: During the preparation of this manuscript, the author used several AI-assisted tools, including OpenAI ChatGPT, OpenAI Codex, Anthropic Claude, and DeepSeek-R1, as auxiliary research and writing tools.

These tools were used for mathematical discussion, exploration and refinement of proof strategies, examination of mathematical arguments, development of possible extensions, and improvement of the organization and exposition of the manuscript. They also assisted with language editing and clarification of technical explanations.

The AI-generated suggestions and outputs were critically evaluated, selectively revised, or discarded by the author. No AI system is responsible for the mathematical results or their validity. The author has reviewed the final manuscript and takes full responsibility for its mathematical correctness, originality, references, and overall content.

\appendix

\section{Local coordinate description of the regular constraint}\label{app:coords}

Suppose $\kappa:V\to\R^q$ is $C^3$ and has constant rank $r\le q$ on an open neighborhood of $S=\kappa^{-1}(0)\cap V$, so that $S$ is an embedded submanifold of dimension $d=N-r$. By the constant-rank theorem \cite{Hir} (which preserves the $C^3$ regularity of $\kappa$), around each $a_0\in S$ there are a neighborhood $W\subset V$, a $C^3$ diffeomorphism $\theta=(x,y):W\to\theta(W)\subset\R^d\times\R^r$, and a local $C^3$ change of coordinates $\chi$ in the target such that $\chi\circ\kappa\circ\theta^{-1}(x,y)=(y,0)\in\R^r\times\R^{q-r}$; in particular $S\cap W=\{y=0\}$. In these coordinates, \eqref{eq:SDE} reads (Proposition~\ref{prop:covariance})
\[
dx_t=\beta(x_t,y_t)\,dt+\sum_{j=1}^m\alpha_j(x_t,y_t)\circ dB^j_t,\qquad dy_t=\gamma(x_t,y_t)\,dt+\sum_{j=1}^m\delta_j(x_t,y_t)\circ dB^j_t .
\]
Tangency of $b$ and $\sigma_j$ to $S$ is equivalent to $\gamma(x,0)=0$ and $\delta_j(x,0)=0$. Consequently, when $y_0=0$, the pair $(x_t,0)$---with $x_t$ solving the reduced $x$-equation---solves the system on $W$, and pathwise uniqueness forces $y_t\equiv0$ until exit from $W$.

\section{It\^o versus Stratonovich constraint preservation}\label{app:ito}

In ambient Euclidean coordinates on $V$, the It\^o drift corresponding to \eqref{eq:SDE} is
\[
c(a)=b(a)+\frac12\sum_{j=1}^mD\sigma_j(a)\,\sigma_j(a).
\]
Even when $b$ and $\sigma_j$ are tangent to $S=\kappa^{-1}(0)$, the It\^o drift $c$ does not satisfy $D\kappa(a)c(a)=0$ when $S$ is curved. Applying It\^o's formula to $\kappa(A_t)$ prior to exit gives
\[
d\kappa(A_t)=D\kappa(A_t)c(A_t)\,dt+\sum_{j=1}^mD\kappa(A_t)\sigma_j(A_t)\,dB^j_t+\frac12\sum_{j=1}^mD^2\kappa(A_t)\big(\sigma_j(A_t),\sigma_j(A_t)\big)\,dt .
\]
Along $S$ we have $D\kappa(a)\sigma_j(a)=0$. Differentiating this identity along the tangent vector field $\sigma_j(a)\in T_aS$ yields
\[
D^2\kappa(a)\big(\sigma_j(a),\sigma_j(a)\big)+D\kappa(a)\,D\sigma_j(a)\,\sigma_j(a)=0,\qquad a\in S .
\]
Combining this with $D\kappa\,b=0$ on $S$, the total drift of $\kappa(A_t)$ on $S$ is
\[
D\kappa\,c+\frac12\sum_jD^2\kappa(\sigma_j,\sigma_j)=D\kappa\,b+\frac12\sum_j\Big(D\kappa\,D\sigma_j\sigma_j+D^2\kappa(\sigma_j,\sigma_j)\Big)=0,
\]
and the martingale part vanishes as well, so the Stratonovich form is exactly the one for which $\kappa(A_t)$ has no drift or noise on $S$: the second-order normal drift $\frac12\sum_jD^2\kappa(\sigma_j,\sigma_j)$ is cancelled by the normal component $D\kappa\,\frac12\sum_jD\sigma_j\sigma_j$ of the It\^o--Stratonovich correction. In particular $D\kappa\,c=-\frac12\sum_jD^2\kappa(\sigma_j,\sigma_j)\ne0$ in general, so the It\^o drift $c$ itself is generally not tangent to $S$; an It\^o equation whose drift and diffusion fields are all merely tangent to $S$ will therefore generally fail to preserve $S$ unless the required second-order compatibility condition is also imposed. This computation is a consistency check; the proof that $A_t$ in fact remains on $S$ is Lemma~\ref{lem:invariance}.

\end{document}